\documentclass[amstex,12pt, amssymb]{article}

\usepackage{mathtext}
\usepackage[cp1251]{inputenc}
\usepackage[T2A]{fontenc}
\usepackage[dvips]{graphicx}
\usepackage{amsmath}
\usepackage{amssymb}
\usepackage{amsxtra}
\usepackage{latexsym}
\usepackage{ifthen}

\newcounter{lemma}[section]

\newcounter{corollary}[section]

\newcounter{remark}[section]

\newcounter{theorem}[section]

\newcounter{proposition}[section]

\newcounter{example}

\numberwithin{equation}{section}

\begin{document}

\markboth{\centerline{D.~ROMASH, E.~SEVOST'YANOV}}{\centerline{LOWER
DISTANCE DISTORTION AND...}}

\def\cc{\setcounter{equation}{0}
\setcounter{figure}{0}\setcounter{table}{0}}

\overfullrule=0pt

%\normalsize\large

\author{D.~ROMASH, E.~SEVOST'YANOV}

\title{\bf LOWER
DISTANCE DISTORTION AND ACL$^{\,-1}$ FOR SOME CLASS OF MAPPINGS}

\date{\today}
\maketitle

%\large
\begin{abstract}
The present paper is devoted to the study of local properties of
mappings with finite distortion. We study open discrete mappings in
the Euclidean space satisfying an inverse Poletsky-type modulus
inequality with an integrable majorant. Using the capacity of
condensers and normal neighborhoods, we establish an
almost-everywhere local lower bound on distance distortion of
Lipschitz-type from below. Besides that, we proved that mappings
with inverse Poletsky inequality are absolutely pre-continuous for
almost all line segments parallel to the coordinate axes.
\end{abstract}


\section{Introduction}

Given a family of paths $\Gamma,$ we say that $\rho:{\Bbb
R}^n\,\rightarrow [0,\infty]$ belongs to ${\rm adm\,}\Gamma$ if and
only if $\int\limits_{\gamma}\rho (x)|dx|\geqslant 1$ for every
locally rectifiable path $\gamma\in \Gamma$. Given $p\geqslant 1,$
we put
$$M_p(\Gamma)=\inf\limits_{\rho \in \,{\rm adm}\,\Gamma}
\int\limits_D \rho^p(x)\,dm(x)\,,$$
while $M_p(\Gamma)$ is called {$p$-modulus of the family of paths
$\Gamma$} in $D.$

\medskip
Modulus distortion estimates for path families are a standard tool
in geometric function theory for analyzing local and boundary
properties of mappings; see, e.g., \cite{MRV$_1$}--\cite{MRV$_3$},
\cite{MRSY$_1$}--\cite{MRSY$_2$}, and \cite{Re}. In this setting,
two types of inequalities frequently appear:
\begin{equation}\label{eq1AA}
M(f(\Gamma))\leqslant \int\limits_D Q(x)\cdot \rho^n (x) \,dm(x)
\end{equation}
and
\begin{equation}\label{eq1AB}
M(\Gamma)\leqslant \int\limits_{f(D)} Q_*(y)\cdot \rho_*^n (y)\,
dm(y)\,,
\end{equation}
where $M(\Gamma)=M_n(\Gamma),$ $Q:D\rightarrow [1, \infty]$ and
$Q_*:f(D)\rightarrow [1, \infty]$ are measurable weights, $\rho\in
{\rm adm\,}\Gamma$, and $\rho_*\in {\rm adm\,}f(\Gamma)$ (cf.\
\cite[Theorems~8.1 and 8.6]{MRSY$_2$}). Recall that $\rho:{\Bbb
R}^n\,\rightarrow [0,\infty]$ belongs to ${\rm adm\,}\Gamma$ if
$\int\limits_{\gamma}\rho (x)|dx|\geqslant 1$ for every locally
rectifiable path $\gamma\in \Gamma$. For quasiregular mappings,
inequality~(\ref{eq1AB}) takes the form
\begin{equation}\label{eq2}
M(\Gamma)\leqslant N(f, A)\cdot K\cdot M(f(\Gamma))\,,
\end{equation}
where
$$N(y, f, A)\,=\,{\rm card}\,\left\{x\in A: f(x)=y\right\}\,,
\qquad N(f, A)\,=\,\sup\limits_{y\in{\Bbb R}^n}\,N(y, f, A)\,,$$
$A\subset D$ is Borel, and $K\geqslant 1$ is given by
$$K={\rm ess \sup}\, K_O(x, f)\,,$$
see \cite[Theorem~3.2]{MRV$_1$} or \cite[Theorem~6.7.II]{Ri}, with
$K_O(x, f)=\Vert f^{\,\prime}(x)\Vert^n/J(x, f)$ when $J(x, f)\ne
0$, $K_O(x, f)=1$ when $f^{\,\prime}(x)=0$, and $K_O(x, f)=\infty$
when $f^{\,\prime}(x)\ne 0$ and $J(x, f)=0$. Analogous bounds hold
more broadly: for mappings of finite length distortion, one has
\begin{equation}\label{eq1C}
M(\Gamma)\leqslant \int\limits_{f(E)}K_I\left(y, f^{\,-1},
E\right)\cdot\rho_*^n(y)\,dm(y)\,,
\end{equation}
for any measurable set $E\subset D$, any path family $\Gamma$ in
$E$, and any $\rho_*\in {\rm adm \,}f(\Gamma)$
(\cite[Theorem~8.5]{MRSY$_2$}).

\medskip
When an open discrete mapping $f$ satisfies~(\ref{eq1AA})
or~(\ref{eq1AB}) with a bounded majorant, the companion inequality
also holds with a bounded weight (\cite[Theorems~6.2 and
7.1]{MRV$_1$}). For unbounded weights, however, the two conditions
behave quite differently: $Q$ in~(\ref{eq1AA}) may be integrable on
a domain while no integrable majorant $Q_*$ exists in~(\ref{eq1AB})
for the same mapping $f$ (see \cite[Examples~6.1 and 6.2]{SevSkv}).

\medskip
In this note we establish local lower bounds on distance distortion
for open discrete mappings governed by the ring-family version
of~(\ref{eq1AB}) (the inverse Poletsky inequality) with an
integrable weight. Whereas direct Poletsky-type inequalities of
form~(\ref{eq1AA}) with locally integrable $Q$ yield upper
Lipschitz-type distortion estimates (see \cite{Sal},
\cite{SalSev$_1$}--\cite{SalSev$_2$}), the inverse inequality
naturally leads to local lower bounds $|f(x)-f(x_0)|\geqslant
C|x-x_0|$ for almost every point $y_0=f(x_0)$ in the image domain.

\medskip
Our argument tracks preimages of spherical rings in ${\Bbb R}^n$,
$n\geqslant 2$, with respect to Lebesgue measure $m$. For sets $A,
B\subset{\Bbb R}^n$, write
$${\rm diam}\,A=\sup\limits_{x, y\in A}|x-y|\,,\quad {\rm dist}\,(A, B)=\inf\limits_{x\in A,
y\in B}|x-y|\,,$$
and abbreviate ${\rm dist}\,(A, B)$ by $d(A, B)$ and ${\rm diam\,}A$
by $d(A)$ when no ambiguity arises. Given sets $E, F$ and a domain
$D$ in $\overline{{\Bbb R}^n}={\Bbb R}^n\cup \{\infty\}$, $\Gamma(E,
F, D)$ denotes all paths $\gamma:[0, 1]\rightarrow \overline{{\Bbb
R}^n}$ with $\gamma(0)\in E$, $\gamma(1)\in F$, and $\gamma(t)\in D$
for all $t\in (0, 1)$.

A pair $E=(A,\,C)$, where $A\subset {\Bbb R}^n$ is open and
$C\subset A$ is compact, is a {\it condenser} in ${\Bbb R}^n$, with
$p$-capacity, $p\geqslant 1,$
\begin{equation}\label{eq4}{\rm cap}_p\,E={\rm
cap}_p\,(A,\,C)=\inf\limits_{u\,\in\,W_0\left(E\right)
}\quad\int\limits_{A}\,|\nabla u|^p\,\,dm(x)\,,
\end{equation}
where $W_0(E)=W_0\left(A,\,C\right)$ consists of all nonnegative ACL
functions $u:A\rightarrow {\Bbb R}$ of compact support in $A$ such
that $u\geqslant 1$ on $C$. By the relation~(1.263) in \cite{Sev},
cf.~\cite[Lemma~5.9]{MRV$_1$}, for $p>n-1$
\begin{equation}\label{2.5} {\rm cap}_p\ E = {\rm cap}\ (A, C)
\geqslant \left(b_n\frac{(d(C))^p}
{(m(A))^{1-n+p}}\right)^{\frac{1}{n-1}}\,,
\end{equation}
where $b_n>0$ depends only on $n$ and $p.$ We also recall
\cite[Proposition~II.10.2]{Ri}.

\medskip
\begin{proposition}\label{pr1}
{\sl\, Let $E=(A,\,C)$ be a condenser in ${\Bbb R}^n$ and let
$\Gamma_E$ be the family of all paths $\gamma:[a,\,b)\rightarrow A$
with $\gamma(a)\in C$ and $|\gamma|\cap(A\setminus F)\ne\varnothing$
for every compact set $F\subset A.$ Then ${\rm cap}\,E=
M(\Gamma_E).$}
\end{proposition}

\medskip
Throughout, closure and boundary are taken in $\overline{{\Bbb
R}^n}$. For $x_0\in {\Bbb R}^n$ and $0<r_1<r_2<\infty$, set
$$B(x_0, r)=\{x\in {\Bbb R}^n: |x-x_0|<r\}\,, \quad \mathbb{B}^n=B(0, 1)\,,$$
$$S(x_0,r) = \{
x\,\in\,{\Bbb R}^n : |x-x_0|=r\}\,, \quad S_i=S(x_0, r_i)\,,\quad
i=1,2\,,$$
$$A(x_0, r_1, r_2)=\{ x\,\in\,{\Bbb R}^n : r_1<|x-x_0|<r_2\}\,.$$
Let $f:D\rightarrow{\Bbb R}^n$, $n\geqslant 2$, and let $Q:{\Bbb
R}^n\rightarrow [0, \infty]$ be Lebesgue measurable with $Q(y)=0$
for $y\in{\Bbb R}^n\setminus f(D)$. For a ring $A=A(y_0, r_1, r_2)$,
let $\Gamma_f(y_0, r_1, r_2)$ denote all paths $\gamma:[a,
b]\rightarrow D$ such that $f(\gamma)\in \Gamma(S(y_0, r_1), S(y_0,
r_2), A(y_0, r_1, r_2))$. Recall that $\Gamma_2<\Gamma_1$
($\Gamma_1$ is {\it minorized} by $\Gamma_2$) means every
$\gamma\in\Gamma_1$ has a subpath in $\Gamma_2$, which implies ${\rm
adm}\,\Gamma_2 \subset {\rm adm}\,\Gamma_1$ and
$M(\Gamma_1)\leqslant M(\Gamma_2)$ (\cite[Theorem~6.4]{Va$_1$}).
Given $p\geqslant 1,$ we say that {\it $f$ satisfies the inverse
Poletsky inequality} at $y_0\in f(D)$ with respect to $p$-modulus,
if
\begin{equation}\label{eq2*A}
M_p(\Gamma_f(y_0, r_1, r_2))\leqslant \int\limits_A Q(y)\cdot \eta^p
(|y-y_0|)\, dm(y)
\end{equation}
for every Lebesgue measurable $\eta:(r_1, r_2)\rightarrow [0,
\infty]$ satisfying
\begin{equation}\label{eqA2}
\int\limits_{r_1}^{r_2}\eta(r)\,dr\geqslant 1 \,.
\end{equation}

\medskip
\begin{theorem}\label{th1}
{\sl\, Let $p\in (n-1, n],$ let $D$ and $D^{\,\prime}$ be domains in
${\Bbb R}^n$, $n\geqslant 2$, and let $f:D\rightarrow D^{\,\prime},$
$f(D)=D^{\,\prime},$ be an open discrete mapping such that, for
every $y_0\in D^{\,\prime}$ there is $r_0=r_0(y_0)>0$ such that the
relations~(\ref{eq2*A})--(\ref{eqA2}) hold for every
$0<r_1<r_2<r_0(y_0).$ If $Q\in L_{\rm loc}^1(D^{\,\prime}),$ then
for almost all $y_0=f(x_0)\in D^{\,\prime}$ and each $x_0\in
\{f^{\,-1}(y_0)\}$ there exists $r_*=r_*(x_0)>0$ and $C>0$ such that
\begin{equation}\label{eq10}
|f(x)-f(x_0)|\geqslant C\cdot |x-x_0|
\end{equation}
for all $x\in B(x_0, r_*).$}
\end{theorem}

\medskip
Another part of our study is devoted to the so-called absolutely
precontinuous mappings, see, e.g., \cite{Ri}. It is well known that
quasiconformal (quasiregular) mappings are absolutely continuous on
almost all line segments in both the forward and inverse directions.
In particular, the following results hold.

\medskip
{\bf Theorem~A.} {\sl\, Quasiconformal and quasiregular mappings are
absolutely continuous on lines, see, e.g.,
\cite[Corollary~31.4]{Va$_1$} and \cite[Lemma~4.11 and Theorem
4.13]{MRV$_1$}. Moreover, quasiregular mappings are absolutely
pre-continuous on almost all paths, see, e.g.,
\cite[Lemma~5.1.II]{Ri}.}

\medskip
{\bf Theorem~B.}{\sl\, Open discrete ring $Q$-mappings
$f:D\rightarrow \overline{{\Bbb R}^n}$ with $Q\in L^1_{loc}$ belongs
to the class $ACL$ in $D,$ see, e.g., \cite[Theorem~2.1]{Sal},
\cite[Theorem~2]{SalSev$_2$}.}

\medskip
{\bf Theorem~C.} {\sl\, Let $p>1,$ $Q:{\Bbb R}^n\rightarrow [0,
\infty]$ be a locally integrable function, $f:D\rightarrow {\Bbb
R}^n$ be an open discrete mapping satisfying the condition
$$
M_p(Z)\leqslant\int\limits_{f(D)}Q(y)\cdot \rho_*^p(y)\,dm(y)
$$
for any cylinder $Z\subset D$ and any function $\rho_*\in {\rm
adm\,}f(\Gamma_Z).$ Then $f\in ACL,$ see \cite[Theorem~1.2]{Sev},
cf. \cite[Theorem~1]{SalSev$_3$}, \cite[Proposition~2.1]{Teng} and
\cite[Lemma~2]{Va$_2$}. }

\medskip
We note that the problem of absolute continuity in the inverse
direction for mappings with an inverse Poletskii inequality has not
been addressed, and we plan to fill this gap here. The corresponding
statement for quasiregular mappings is known as Poletskii's lemma,
see \cite[Lemma~5.1.II]{Ri}, which for mappings of Sobolev classes
was also obtained in \cite{KO}. We also point out that the
corresponding statement is obtained in some weakened version, that
is, when a mapping is absolutely continuous along almost all line
segments (rather than paths) in the inverse direction. The main
ideas used in the proof go back to \cite{Sal} and \cite{SalSev$_2$}.

\medskip
Given $p\geqslant 1$ and a Lebesgue measurable function $Q_*:{\Bbb
R}^n\rightarrow [0, \infty]$ we say that {\it $f$ satisfies the
inverse Poletsky inequality with respect to $p$-modulus,} if
(\ref{eq1AB}) holds for all $\rho_*\in {\rm adm\,}f(\Gamma).$
Following \cite[Section~2.5]{Va$_1$} or \cite[Section~5.II]{Ri}, let
us consider the next definitions. The {\it length of the path
$\gamma$ on $[a, b]$} is defined as follows:
$$
l(\gamma):=\sup\sum_{i=1}^n d(\gamma(t_i), \gamma(t_{i-1})),
$$
where the supremum is taken over all partitions $a=t_0\leqslant
t_1\leqslant\ldots \leqslant t_n:=b$. If $l(\gamma)<\infty$, the
path $\gamma$ is said to be rectifiable; then the length function
$s_{\gamma}(t)$ equal to the length of $\gamma_{[a, t]}$, $t\in
[a,b]$, is well defined. In this case,
$$
\gamma(t)=\gamma^0\circ s_{\gamma}(t),
$$
where $\gamma^0$ is called the {\it normal representation} of
$\gamma$. We say that $f$ is {\it absolutely precontinuous} on
$\widetilde{\gamma},$ if $\gamma_*(s)$ is absolutely continuous
while $f(\gamma_*(s))=\widetilde{\gamma}^0(s)$ and $s\in [0,
l(\widetilde{\gamma})]$ in the natural parameter of
$\widetilde{\gamma}.$ The path $\gamma_*(s)$ is called {\it
$f$-representation of $\gamma$ with respect to
$\widetilde{\gamma}.$}

We say that $f$ is {\it absolutely precontinuous} on
$\widetilde{\gamma},$ if $\gamma$ is absolutely continuous while
$f(\gamma)=\widetilde{\gamma}.$ We say that a property $P$ holds for
{\it $p$-a.e.} (almost every) path in a family ${\cal S}$ if a
subfamily of all subpaths in ${\cal S},$ for which $P$ fails, has
the $p$-modulus zero.

\medskip
Let $D$ be an open subset of~${\Bbb R}^n$ and $I=\{y\in{\Bbb
R}^n:a_i<y_i<b_i$, $i=1,\dots,n\}$ an open $n$-dimensional interval
with $\overline{I}\subset f(D).$ Given $p\geqslant 1,$ a mapping
$f:D\rightarrow {\Bbb R}^n$ is {\it $p$-absolutely precontinuous on
lines,} abbr. $f\in ACL_p^{\,-1},$ if the path $\gamma_*$ is
absolutely continuous for $p$-a.e. segments $\widetilde{\gamma}$ in
$I$ which are parallel to coordinate axes, where $\gamma_*$ is
$f$-representation of $\gamma$ with respect to $f,$ i.e.,
$f(\gamma)=\widetilde{\gamma}$ and
$f(\gamma_*(s))=\widetilde{\gamma}^{0}(s).$ A mapping
$f:D\rightarrow {\Bbb R}^n$ is {\it $p$-absolutely precontinuous on
lines,} abbr. $f\in ACL_p^{\,-1},$ if the above is true for any such
$I.$ The following result holds.

\medskip
\begin{theorem}{}\label{th2}
{\sl\, Let $D,$ $D^{\,\prime}$ be domains in ${\Bbb R}^n,$
$n\geqslant 2$, and let $p>n-1.$ Let $Q_*:{\Bbb R}^n\rightarrow [0,
\infty]$ be a Lebesgue measurable function and let $f:D\rightarrow
D^{\,\prime}$ be an open discrete mapping satisfying~(\ref{eq1AB})
for any $\rho_*\in {\rm adm\,}f(\Gamma).$ If $Q_*\in L_{\rm
loc}^1(D^{\,\prime}),$ then $f\in ACL_p^{\,-1}.$}
\end{theorem}

\medskip
\begin{remark}\label{rem1}
Let $I=\{y\in{\Bbb R}^n:a_i<y_i<b_i,\ i=1,\ldots,n\}$ be an
$n$-dimensional interval in ${\Bbb R}^n.$ Then $I=I_0\times J$ while
$I_0$ is an $(n-1)$-dimensional interval in ${\Bbb R}^{n-1}$ and $J$
is an open segment of the axis $x_n$, $J=(a, b)$. We identify ${\Bbb
R}^{n-1}\times {\Bbb R}$ with ${\Bbb R}^n$. Observe that, it is
sufficient to obtained Theorem~\ref{th2} for almost all segments
$J_z=\{z\} \times J,$ $z\in I_0,$ for which the path $\gamma_*$ is
$f$-representation of $\gamma$ with respect to $f,$ i.e.,
$f(\gamma_*(s))=\widetilde{\gamma}^{0}(s)=J_z(s)=\{z\} \times J(s),$
$J(s)=s,$ $s\in (a, b).$ Here we mean ``almost everywhere'' in the
sense of Lebesgue measure in ${\Bbb R}^{n-1}.$

\medskip
Indeed, let $A_0$ be a set of all $z\in I_0$ for which $J_z$
corresponds to some path $\gamma_*$ which is not absolutely
continuous. If $m_{n-1}(A_0)=0,$ then by the Fubini theorem the set
$A_0\times J$ also has $n$-dimensional measure zero. Due to the
regularity of the Lebesgue measure, there exists a Borel set
$B\subset {\Bbb R}^n$ such that $A_0\times J\subset B$ and
$m(A_0\times J)=m(B)=0,$ where $m$ is the Lebesgue measure in ${\Bbb
R}^n.$ Arguing similarly to the proof of
\cite[Theorem~33.1]{Va$_1$}, we set
$$\rho(x)= \left \{\begin{array}{rr}\infty, & x\in B,
\\ 0 , & x \notin B\ .
\end{array} \right.$$
Observe that, $\rho$ is a Borel function. Let $\Gamma_0$ be a family
of all segments $J_z,$ $z\in A_0.$ Observe that
$$\int\limits_{J_z}\rho(x)\,ds=\int\limits_{a}^{b}
\rho(z, s)\,ds=\infty$$
for each $z\in A_0.$ Then $\rho\in{\rm adm}\,\Gamma_0.$ However, by
the definition of $p$-modulus, $M_p(\Gamma_0)\leqslant
\int\limits_{{\Bbb R}^n}\rho^p(x)\,dm(x)=0.$
\end{remark}

\section{Proof of Theorem~\ref{th1}}

{\it Proof of Theorem~\ref{th1}.} The proof used some ideas from
papers~\cite[Theorem~7.1]{MRV$_1$}, \cite[Theorem~3.2]{SalSev$_1$}
and \cite[Theorem~1]{SalSev$_2$}. In particular, we used the notion
and properties of normal neighborhoods,  see, e.g.,
\cite[Section~2.4]{MRV$_1$}.

\medskip
Let $G_k,$ $k=1,2,\ldots ,$ be an exhaustion of $D$ by domains $G_k$
with a compact closure and let $E_k$ be a set of all points $y_0\in
f(D)$ for which the statement of Theorem~\ref{th1} does not hold for
the mapping $f_k:=f|_{G_k}.$ Let also $E$ be a set of all points
$y_0\in f(D)$ for which the statement of Theorem~\ref{th1} does not
hold for the mapping $f.$ Observe that,
$E=\bigcup\limits_{k=1}^{\infty} E_k.$ By the countable
subadditivity of the Lebesgue measure, $m(E)=0$ whenever $m(E_k)=0$
for all $k\in {\Bbb N}.$ Thus, it is sufficient to prove the
statement of Theorem~\ref{th1} for any such $G_k$ and, consequently,
we may consider that $D$ is a bounded domain.

\medskip Fix $x_0\in D$ and put $y_0:=f(x_0)$. For $0<r<\infty$, let
$U(x_0, f, r)$ be the $x_0$-component of $f^{\,-1}(B(y_0, r))$.
By~\cite[Lemma~2.9]{MRV$_1$}, there is $r_0=r_0(x_0)>0$ such that
for every $0<r<r_0$, $U(x_0, f, r)$ is a connected compact subset of
$D$ with $f(U(x_0, f, r))=B(y_0, r)$, $\overline{B(y_0, r)}\subset
D^{\,\prime}$, and $f(\partial U(x_0, f, r))=S(y_0, r)$, and $U(x_0,
f, r_2)\setminus \overline{U(x_0, f, r_1)}$ is a ring for
$0<r_1<r_2<r_0$.

\medskip
Since $D$ is bounded, $\Phi(B):=m(f^{\,-1}(B))$ is an additive set
function on Borel sets (\cite[Section~5.I]{Sa}). Thus,
by~\cite[Theorem~5.4.IV]{Sa} (differentiation with respect to balls)
\begin{equation}\label{eq1}
\lim\limits_{r\rightarrow 0} \frac{m(f^{\,-1}(B(y_0, 2r)))}{m(B(y_0,
2r))}<\infty
\end{equation}
for almost all $y_0\in D^{\,\prime}.$ The relation~(\ref{eq1})
includes the existing of the limit here, as mentioned above. Besides
that, since $Q\in L_{\rm loc}^1(D^{\,\prime})$, Lebesgue's
differentiation theorem (\cite[Theorem~6.3.IV]{Sa}) gives
\begin{equation}\label{eq5B} \lim\limits_{r\rightarrow 0}
\left(\frac{1}{m(B(y_0, 2r))}\cdot \int\limits_{B(y_0,
2r)}Q(y)\,dm(y)\right)^{\frac{n-1}{p}}= Q^{(n-1)/p}(y_0)<\infty
\end{equation}
for almost every $y_0\in D^{\,\prime}$.

\medskip
Let $y_0\in D^{\,\prime}$ be such that the limits in~(\ref{eq1}) and
(\ref{eq5B}) exist and finite. For $x=x_0$, inequality~(\ref{eq10})
holds trivially. Now take $x\in U(x_0, f, r_0)\setminus\{x_0\}$;
since $f$ is discrete, shrinking $r_0$ if needed, we may assume
$r:=|f(x)-f(x_0)|>0$ with $2r<r_0$. Consider the condenser
$E=(B(y_0, 2r), \overline{B(y_0, r)})$ and the ring $A:=A(y_0, r,
2r)$. Since every path in $\Gamma(\partial U(x_0, f, r), \partial
U(x_0, f, 2r), D)$ has a subpath whose image under $f$ belongs to
$\Gamma_f(y_0, r, 2r)$, condition~(\ref{eq2*A}) gives
\begin{equation}\label{eq2A}
M_p(\Gamma(\partial U(x_0, f, r),
\partial U(x_0, f, 2r), D))\leqslant M_p(\Gamma_f(y_0, r, 2r))\leqslant
\int\limits_A Q(y)\cdot \eta^p(|y-y_0|)\, dm(y)
\end{equation}
for any measurable $\eta$ with
\begin{equation}\label{eq4A}
\int\limits_{r}^{2r}\eta(t)\,dt\geqslant 1\,.
\end{equation}
Next, $E_*=(\overline{U(x_0, f, r)}, U(x_0, f, 2r))$ is a condenser
(\cite[Lemma~2.9]{MRV$_1$}). Let $\Gamma_{E_*}$ be the path family
associated with $E_*$ in Proposition~\ref{pr1}. We check that
\begin{equation}\label{eq5}
M_p(\Gamma_{E_*})\leqslant M_p(\Gamma(\partial U(x_0, f, r),
\partial U(x_0, f, 2r), D))\,.
\end{equation}
If $\gamma\in \Gamma_{E_*}$, $\gamma:[a, b)\rightarrow D$, is
rectifiable, then $\gamma(b):=\lim\limits_{t\rightarrow
b-0}\gamma(t)$ exists (\cite[Theorem~3.2]{Va$_1$}) and lies in
$\partial U(x_0, f, 2r)$ (otherwise $|\gamma|$ would be compact
inside $\overline{U(x_0, f, 2r)}$). Let $\Gamma^*_{E_*}$ be the
rectifiable paths in $\Gamma_{E_*}$. Then
$M_p(\Gamma^*_{E_*})=M_p(\Gamma_{E_*})$
(\cite[Corollary~6.10]{Va$_1$}), and $\Gamma^*_{E_*}$ shares the
same admissible functions as $\Gamma(\overline{U(x_0, f, r)},
\partial U(x_0, f, 2r), U(x_0, f, 2r))$, so
\begin{equation}\label{eq5A}
M_p(\Gamma(\overline{U(x_0, f, r)}, \partial U(x_0, f, 2r), U(x_0,
f, 2r)))=M_p(\Gamma^*_{E_*})=M_p(\Gamma_{E_*})\,.
\end{equation}
Since
$$\Gamma(\overline{U(x_0, f, r)}, \partial U(x_0, f, 2r), U(x_0, f,
2r))> \Gamma(\partial U(x_0, f, r), \partial U(x_0, f, 2r), U(x_0,
f, 2r))$$ (see, e.g., \cite[Theorem~1.I.5.46]{Ku}),
\cite[Theorem~6.4]{Va$_1$} yields
\begin{gather}\nonumber
M_p(\Gamma(\overline{U(x_0, f, r)}, \partial U(x_0, f, 2r), U(x_0,
f, 2r))) \\ \label{eq6}\leqslant M_p(\Gamma(\partial U(x_0, f, r),
\partial U(x_0, f, 2r), U(x_0, f, 2r)))\,.
\end{gather}
Combining~(\ref{eq5A}) and~(\ref{eq6}) gives~(\ref{eq5}).

By~(\ref{2.5}) and Proposition~\ref{pr1},
\begin{equation}\label{eq3A}
M_p(\Gamma_{E_*})\geqslant
b^{\frac{1}{n-1}}_n\cdot\frac{\{d(\overline{U(x_0, f,
r)})\}^{\frac{p}{n-1}}}{\{m(U(x_0, f, 2r))\}^{\frac{1-n+p}{n-1}}}\,,
\end{equation}
and together with~(\ref{eq2A}) and~(\ref{eq5}) this gives
\begin{equation}\label{eq3B}
b^{\frac{1}{n-1}}_n\cdot\frac{\{d(\overline{U(x_0, f,
r)})\}^{\frac{p}{n-1}}}{\{m(U(x_0, f,
2r))\}^{\frac{1-n+p}{n-1}}}\leqslant \int\limits_A Q(y)\cdot \eta^p
(|y-y_0|)\, dm(y)
\end{equation}
for every $\eta$ satisfying~(\ref{eq4A}). Choosing $\eta(t)=1/r$ on
$(r, 2r)$ and $\eta(t)=0$ otherwise, we obtain
$$b^{\frac{1}{n-1}}_n\cdot\frac{\{d(\overline{U(x_0, f,
r)})\}^{\frac{p}{n-1}}}{\{m(U(x_0, f,
2r))\}^{\frac{1-n+p}{n-1}}}\leqslant \frac{1}{r^p}\cdot
\int\limits_{B(y_0, 2r)}Q(y)\,dm(y)\,,$$
hence
\begin{equation}\label{eq3C}
d(\overline{U(x_0, f, r)})\leqslant (m(U(x_0, f,
2r)))^{\frac{1-n+p}{p}}\cdot
b^{-\frac{1}{p}}_n\cdot\left(\frac{1}{r^n} \int\limits_{B(y_0,
2r)}Q(y)\,dm(y)\right)^{\frac{n-1}{p}}\,.
\end{equation}
Writing $\Omega_n:=m(\mathbb{B}^n)$, we have $m(B(y_0,
2r))=\Omega_n(2r)^n$, so~(\ref{eq3C}) implies
\begin{gather}
\frac{d(\overline{U(x_0, f, r)})}{r}\nonumber\\
\label{eq3D} \leqslant \left(\frac{m(U(x_0, f, 2r))}{m(B(y_0,
2r))}\right)^{\frac{1-n+p}{p}}\cdot c\left(\frac{1}{m(B(y_0, 2r))}
\int\limits_{B(y_0, 2r)}Q(y)\,dm(y)\right)^{\frac{n-1}{p}}\,,
\end{gather}
where
$c=2^{\frac{n(n-1)}{p}}\Omega_n^{\frac{n-1}{p}}b_n^{-\frac{1}{p}}.$
Moreover,
\begin{equation}\label{eq6B}\left(\frac{m(U(x_0, f, 2r))}{m(B(y_0,
2r))}\right)^{\frac{1-n+p}{p}}\leqslant
\left(\frac{m(f^{\,-1}(B(y_0, 2r)))}{m(B(y_0,
2r))}\right)^{\frac{1-n+p}{p}}\,.
\end{equation}
By~(\ref{eq1}) and~(\ref{eq6B}),
\begin{equation}\label{eq7A}
\limsup\limits_{r\rightarrow 0}\left(\frac{m(U(x_0, f,
2r))}{m(B(y_0, 2r))}\right)^{\frac{1-n+p}{p}}\leqslant C_0<\infty\,.
\end{equation}
Combining~(\ref{eq3D}), (\ref{eq5B}), and~(\ref{eq7A}) yields a
constant $0<C_1<\infty$ such that
\begin{equation}\label{eq8}
\limsup\limits_{r\rightarrow 0}\frac{d(\overline{U(x_0, f,
r)})}{r}\leqslant C_1<\infty\,.
\end{equation}
Since $r = \vert{}f(x) - f(x_0)\vert{}$ and $\vert{}x - x_0\vert{}
\leqslant d(\overline{U(x_0, f, r)})$, setting $C := (2C_1)^{-1}$ we
obtain $$C\,\vert{}x - x_0\vert{} \leqslant \vert{}f(x) -
f(x_0)\vert{}$$for all $x \in B(x_0, r_*(x_0))$, where $r_*(x_0) :=
{\rm dist}\,(x_0, \partial U(x_0, f, r_0^{\,\prime}))$ and
$r_0^{\,\prime} \in (0, r_0(x_0))$ is chosen sufficiently small so
that $d(\overline{U(x_0, f, r)}) \leqslant 2C_1 r$ for all $r \in
(0, r_0^{\,\prime})$.~$\Box$

\section{Proof of Theorem~\ref{th2}}

{\it Proof of Theorem~\ref{th2}.} Let $I\subset f(D),$
$\overline{I}\subset f(D),$ be an open $n$-dimensional interval. We
need to prove that the mapping $f: D\rightarrow {\Bbb R}^n$ is
$p$-absolutely precontinuous on lines. In other words, we need to
prove that the path $\gamma_*$ is absolutely continuous for $p$-a.e.
segments $\widetilde{\gamma}$ in $I$ which are parallel to
coordinate axes, where $\gamma_*$ is $f$-representation of $\gamma$
with respect to $f,$ i.e., $f(\gamma)=\widetilde{\gamma}$ and
$f(\gamma_*(s))=\widetilde{\gamma}^{0}(s).$ Let $G_k,$ $k=1,2,\ldots
,$ be an exhaustion of $D$ by domains $G_k$ with a compact closure
and let $\Gamma_k$ be a family of all segments $\widetilde{\gamma}$
in $I$ which are parallel to coordinate axes for which $\gamma_*$
belongs to $G_k$ while $\gamma_*$ is not absolutely continuous. Let
also $\Gamma$ be a family of all segments $\widetilde{\gamma}$ in
$I$ which are parallel to coordinate axes for which $\gamma_*$ is
not absolutely continuous. Obviously,
$\Gamma=\bigcup\limits_{k=1}^{\infty}\Gamma_k.$ The statement of
Theorem~\ref{th2} will be proved whenever we show that
$M_p(\Gamma)=0.$ But, by the countable subadditivity of the
$p$-modulus of families of paths (see, e.g.,
\cite[Theorem~6.2]{Va$_1$}), $M_p(\Gamma)\leqslant
\sum\limits_{k=1}^{\infty}M_p(\Gamma_k).$ Thus, it is sufficient to
prove that $M_p(\Gamma_k)=0.$ Consequently, it is sufficient to
consider the case when $f$ is defined in some domain $G$ with a
compact closure in ${\Bbb R}^n$ and $f:G\rightarrow {\Bbb R}^n$
while $I\subset f(G)$ is an open $n$-dimensional interval with
$\overline{I}\subset f(G).$

\medskip
Let $I=\{y\in{\Bbb R}^n:a_i<y_i<b_i,\ i=1,\ldots,n\}$ be an
$n$-dimensional interval in ${\Bbb R}^n$ mentioned above. Then
$I=I_0\times J$ while $I_0$ is an $(n-1)$-dimensional interval in
${\Bbb R}^{n-1}$ and $J$ is an open segment of the axis $x_n$,
$J=(a, b)$. We identify ${\Bbb R}^{n-1}\times {\Bbb R}$ with ${\Bbb
R}^n$. We prove that for almost everywhere segments $J_z=\{z\}
\times J,$ $z\in I_0,$ the path $\gamma_*$ is absolutely continuous,
where $\gamma_*$ is $f$-representation of $\gamma$ with respect to
$f,$ i.e., $f(\gamma_*(s))=\widetilde{\gamma}^{0}(s)=J_z(s)=\{z\}
\times J(s),$ $J(s)=s,$ $s\in [a, b].$ In turn, it means that the
above is true for $p$-a.e. such segments, see Remark~\ref{rem1}.

\medskip
For any $y_0\in J_z$ and for $0<r<\infty$ let $U(x_0, f, r)$ be the
$x_0$-component of $f^{\,-1}(B(y_0, r)),$ where $x_0\in |\gamma_*|.$
By~\cite[Lemma~2.9]{MRV$_1$}, there is $r_0=r_0(x_0)>0$ such that
for every $0<r<r_0$, $U(x_0, f, r)$ is a connected compact subset of
$D$ with $f(U(x_0, f, r))=B(y_0, r).$ Now, let
$\bigcup\limits_{y_0\in J_z}B(y_0, r_0(x_0))$ be an open cover of
$J_z.$ By the Heine-Lebesgue-Borel theorem we may choose a finite
subcover $\bigcup\limits_{k=0}^{N}B(y_k, r_k)$ of $J_z.$ Now,
$\bigcup\limits_{k=0}^{N}U(x_k, f, r_k)$ is a cover of $\gamma_*$
while $\overline{\bigcup\limits_{k=0}^{N}U(x_k, f, r_k)}$ is a
compactum in $G.$ We may consider that
\begin{gather*}
y_0=(z, a)=f(\gamma_*(a))=f(\gamma_*(t_0)), y_1=(z,
t_1)=f(\gamma_*(t_1)),\ldots , \\ y_{N-1}=(z,
t_{N-1})=f(\gamma_*(t_{N-1})), y_{N}=(z,
t_N)=f(\gamma_*(t_{N}))=f(\gamma_*(b)).
\end{gather*}
Correspondingly,
\begin{gather*}
x_0=\gamma_*(t_0)=\gamma_*(a), x_1=\gamma_*(t_1),\ldots,
x_{N-1}=\gamma_*(t_{N-1}), x_{N}=\gamma_*(t_{N})=\gamma_*(b).
\end{gather*}
Due to the connectedness of the segment $J_z,$ $B(y_0, r_0)\cap
\bigcup\limits_{k=1}^{N}B(y_k, r_k)\ne \varnothing.$ We may consider
that $B(y_0, r_0)\cap B(y_1, r_1)\ne \varnothing.$ Let
$f(\gamma_*(p_1))\in B(y_0, r_0)\cap B(y_1, r_1).$ Due to the
connectedness of $J_z,$ $(B(y_0, r_0)\cup B(y_0, r_1))\cap
\bigcup\limits_{k=1}^{N}B(y_k, r_k)\ne \varnothing.$ We may consider
that $B(y_2, r_2)\cap B(y_3, r_3)\ne\varnothing.$ Let
$f(\gamma_*(p_2))\in B(y_2, r_2)\cap B(y_3, r_3).$ Etc. Observe
that, the segments
\begin{gather*}[f(\gamma_*(t_0)), f(\gamma_*(p_1))], [f(\gamma_*(p_1)),
f(\gamma_*(t_1))], [f(\gamma_*(t_1)), f(\gamma_*(p_2))],
[f(\gamma_*(p_2)), f(\gamma_*(t_2))],\ldots
\end{gather*}
etc. belong to the corresponding ball $B(y_0, r_0),$ $B(y_1, r_1),$
$B(y_1, r_1),$ $B(y_2, r_2),$ etc. The corresponding path
$\gamma_*|_{[t_0, p_1]},$ $\gamma_*|_{[p_1, t_1]},$
$\gamma_*|_{[t_1, p_2]},$ $\gamma_*|_{[p_2, t_2]},\ldots$ belongs to
the corresponding domain $U(x_0, f, r_0),$ $U(x_1, f, r_1),$ $U(x_1,
f, r_1),$ $U(x_2, f, r_2),$ etc. Obviously, the absolute continuity
of $\gamma_*$ may be reduced to the absolute continuity of all paths
$\gamma_*|_{[t_0, p_1]},$ $\gamma_*|_{[p_1, t_1]},$
$\gamma_*|_{[t_1, p_2]},$ $\gamma_*|_{[p_2, t_2]},\ldots$ in $U(x_0,
f, r_0),$ $U(x_1, f, r_1),$ $U(x_1, f, r_1),$ $U(x_2, f, r_2),$
respectively. Observe that, $f$ is closed in $U(x_i, f, r_i),$
$i=1,2,\ldots , N.$ Thus, we may now consider that $f$ is closed in
$G.$

\medskip
Let $g:=f|_{G}.$ Consider the set function
$\Phi(B)=m\left(g^{\,-1}(B\times J)\right)$ defined over the algebra
of all Borel sets $B$ in $I_0.$ Observe that $\Phi(B)$ is an
additive set function on Borel sets (\cite[Section~5.I]{Sa}), so
by~\cite[Theorem~5.4.IV]{Sa}
\begin{equation}\label{2.1}
\varphi(z)=\lim\limits_{r\rightarrow
0}\frac{\Phi(B(z,r))}{\Omega_{n-1}r^{n-1}}<\infty
\end{equation}
for a.e. $z\in I_0$ where $B(z, r)$ is a ball in ${\Bbb R}^{n-1}$
centered at the point $z\in I_0$ of the radius $r$ and
$\Omega_{n-1}$ is a volume of the unit ball in ${\Bbb R}^{n-1}$.

Let $\Delta_i, \, i=1,2,...,$ be some  enumeration  $S$ of all
intervals  in $J$ such that  $\overline{\Delta_i}\subset J$ and the
ends of $\Delta_i$ are the rational numbers. Set
$$
\varphi_i(z):=\int\limits_{\Delta_i}Q_*(z, y_n)\,dy_n.
$$
Then by the Fubini theorem, see e.g. III. 8.1 in \cite{Sa}, the
functions $\varphi_i(z)$  are a.e. finite and integrable in $z\in
I_0$. In addition, by the Lebesgue theorem about the
differentiability of the indefinite integral (see, e.g.,
\cite[Theorem~6.1.IV]{Sa})
\begin{equation}\label{2.2}
\lim\limits_{r\rightarrow 0}\frac{\Phi_i(B(z,
r))}{\Omega_{n-1}r^{n-1}}=\varphi_i(z)<\infty\quad{\rm a.e.\,}z\,,
\end{equation}
where $\Phi_i$ for a fixed $i=1,2,\ldots $ is the set function
$$
\Phi_i(B)=\int\limits_{B}\varphi_i(\zeta)\,d\zeta
$$
given over the algebra of all Borel sets $B$ in $I_0.$

\medskip
We show that $\gamma_*$ is absolutely continuous on each segment
$J_z, z\in I_0$, where the finite limits (\ref{2.1}) and (\ref{2.2})
exist and $\int\limits_{a}^bQ_*(z, y_n)\,dy_n<\infty.$ Fix one of
such a point $z.$ We have to prove that the sum of the type
$|\gamma_*(s_{i+1})-\gamma_*(s_{i})|$ of mutually disjoint segments
$(s_i, s_{i+1})$ in $J_z=\{z\}\times J$ tends to zero together with
the total length of the segments. By the continuity of $\gamma_*$ it
is sufficient to verify this fact only for mutually disjoint
segments $(s_i, s_{i+1})$ with rational ends in $J_z$. So, let
$\Delta_i^{*}=\{z\}\times\overline{\Delta_i}\subset J_z$ where
$\Delta_i\in S,\, i=1,...,k$ under the corresponding re-enumeration
of $S$, are mutually disjoint intervals. Without loss of generality,
we may assume that $\overline{\Delta_i}\, ,i=1,...,k$ are also
mutually disjoint.
\medskip

Let $\delta>0$ be an arbitrary  rational number which is less than
half of the minimum of the distances between ${\Delta^*_i}\,
,i=1,...,k$, and also less than their distances to the end-points of
the interval $J_z$. Let $\Delta^*_i=\{ z\} \times
[\alpha_i,\beta_i]$ and $A_i=A_i(r)=B(z,r)\times(\alpha_i-\delta,
\beta_i+\delta),$ $i=1,...,k ,$ where $B(z,r)$ is an open ball in
$I_0\subset \Bbb{R}^{n-1}$  centered at the point  $z$ of the radius
$r>0$. Now, we have $f(\gamma_*(s))=J_z(s).$ Put
$\theta_i:=|\gamma_*|_{[\alpha_i, \beta_i]}|.$

\medskip
Observe that, $A_i$ is an open set. Let $U_i$ be a component of
$g^{\,-1}(A_i)$ containing $\theta_i.$ Observe that, $E_i:=(U_i,
\theta_i)$ is a condenser. In addition, since $\overline{A_i}$ is
compact for sufficiently small $r, \delta>0$ and $g$ is closed in
$G$ by the assumption, $\overline{U_i}$ is also compact in $G$ (see,
e.g., \cite[Theorem~3.3]{Vu}). Now, by Lemma~2.5 in \cite{MRV$_1$}
$U_i$ is a normal domain of $g,$ in particular, $\partial
g(U_i)=g(\partial U_i).$

\medskip
Let $\Gamma_i$ be a family of paths joining $\theta_i$ and $\partial
U_i$ in $U_i.$ Let $\gamma\in \Gamma_i.$ Since $\partial
g(U_i)=g(\partial U_i),$ we have that $g(\gamma)\in
\Gamma(\Delta_i^{*},  A_i, \partial A_i).$ Since $E_i:=(U_i,
\theta_i)$ is a condenser, by~\cite[Proposition~10.2.II Ch. II]{Ri}
\begin{equation}\label{eq5C}
{\rm cap}_p(E_i)=M_p(\Gamma_i)\,.
\end{equation}
Observe that, a function
$$ \rho_{*i}(x)\,=\,\left
\{\begin{array}{rr} \frac{1}{r}, & x\in A_i, \\
0, & x\not\in A_i
\end{array}\right.
$$
is admissible for $g(\Gamma(\theta_i, \partial U_i, U_i))\subset
\Gamma(\Delta_i^{*},  A_i, \partial A_i)$ whenever $r<\delta.$ Now,
by the relations~(\ref{eq1AB}) and (\ref{eq5C}) we obtain that
\begin{equation}\label{3.4}
{\rm cap}_p(E_i)\leqslant\, \frac{1}{r^p}\int\limits_{A_i} Q_*(y)\,
dm(y)\,.
\end{equation}
By the Kruglikov inequality, see, e.g., the relation~(1.263) in
\cite{Sev},
\begin{equation}\label{3.5}
{\rm cap}_p\,E_i\geqslant
\left(c\frac{d_i^p}{m_i^{1-n+p}}\right)^{\frac{1}{n-1}}
\end{equation}
where $d_i$ is a diameter of the set $\theta_i,$ $m_i$ is a volume
of $U_i$ and $c$  is a constant depending only on $n$ and $p$.

Combining (\ref{3.4}) and (\ref{3.5}), we obtain that
\begin{equation}\label{3.6}
\left(\frac{d_i^p}{m_i^{1-n+p}}\right)^{\frac{1}{n-1}}\leqslant
\frac{c_1}{r^p}\int\limits_{A_i} Q_*(y)\, dm(y)
\end{equation}
with a constant $c_1$ depending only on $n$ and $p$, for all $i = 1,
\dots, k$.

Arguing similarly to \cite{SalSev$_1$}, by the discrete H\"{o}lder
inequality see e.g. (17.3) in \cite{BB}, we obtain
%\begin{equation}\label{3.7}
$$\sum\limits_{i=1}^{k} d_i\leqslant\left(\sum\limits_{i=1}^{k}\left(
\frac{d_i^p}{m_i^{1-n+p}}\right)^{\frac{1}{n-1}}
\right)^{\frac{n-1}{p}}\left(\sum\limits_{i=1}^{k}
m_i\right)^{\frac{1-n+p}{p}}\,,$$
%\end{equation}
i.e.
%\begin{equation}\label{3.8}
$$\left(\sum\limits_{i=1}^{k}
d_i\right)^p\leqslant\left(\sum\limits_{i=1}^{k}\left(
\frac{d_i^p}{m_i^{1-n+p}}\right)^{\frac{1}{n-1}}
\right)^{n-1}[\Phi(B(z,r))]^{1-n+p}.$$
%\end{equation}
%
By (\ref{3.6})
%
%\begin{equation}\label{3.9}
$$\left(\sum\limits_{i=1}^{k} d_i\right)^p\leqslant c_2
\left[\frac{\Phi(B(z,r))}{\Omega_{n-1}r^{n-1}}\right]^{1-n+p}
\left(\sum\limits_{i=1}^{k}\frac{\int\limits_{A_i}Q_*(y)\,dm(y)}
{\Omega_{n-1}r^{n-1}}\right)^{n-1}$$
%\end{equation}
where $c_2$ depends only on $n$ and $p$. Passing to the limit first
as $r\rightarrow 0$ and then as $\delta\rightarrow 0$, we obtain
\begin{equation}\label{3.10}
\left(\sum\limits_{i=1}^{k} d_i\right)^p\leqslant c_2\,
[\varphi(z)]^{1-n+p}\left(\sum\limits_{i=1}^{k}\varphi_i(z)
\right)^{n-1}\,.\end{equation}
Finally, by~(\ref{3.10}), since $\int\limits_{a}^bQ_*(z,
y_n)\,dy_n<\infty$ by the assumption, the absolute continuity of the
indefinite integral of $Q_*$ over the segment $J_z$ implies the
absolute continuity of the path~$\gamma_*$ by the parameter $s\in
[a, b].$ The theorem is proved.~$\Box$

\medskip
\medskip
{\bf \noindent Denys Romash} \\
Zhytomyr Ivan Franko State University,  \\
40 Velyka Berdychivs'ka Str., 10 008 Zhytomyr, UKRAINE \\
dromash@num8erz.eu

\medskip
\medskip
{\bf \noindent Evgeny Sevost'yanov} \\
{\bf 1.} Zhytomyr Ivan Franko State University,  \\
40 Velyka Berdychivs'ka Str., 10 008 Zhytomyr, UKRAINE \\
{\bf 2.} Institute of Applied Mathematics and Mechanics\\
of NAS of Ukraine, \\
19 Henerala Batyuka Str., 84 116 Slov'yansk, UKRAINE\\
esevostyanov2009@gmail.com

\end{document}